\documentclass[smallextended,envcountsect]{svjour3}

\smartqed
\usepackage{graphicx}
\journalname{}

\usepackage{amsmath,amssymb,amsfonts,amsopn}
\usepackage{graphicx}
\usepackage{epstopdf}
\usepackage{enumitem}
\usepackage{tabularx}
\usepackage{booktabs}
\usepackage{algorithm}
\usepackage{algpseudocode}
\usepackage{xcolor}
\usepackage{multirow}
\usepackage{float}
\usepackage{subcaption}
\usepackage{longtable}
\usepackage{bm}
\usepackage{caption}
\usepackage{hyperref}

\ifpdf
\DeclareGraphicsExtensions{.eps,.pdf,.png,.jpg}
\else
\DeclareGraphicsExtensions{.eps}
\fi

\newcommand{\R}{\mathbb{R}}

\newcommand{\eps}{\varepsilon}
\newcommand{\hatkappa}{\hat{\kappa}}
\newcommand{\barv}{\bar{v}}
\newcommand{\dxf}{d_x^f}
\newcommand{\dsf}{d_s^f}
\newcommand{\fdx}{\Delta^f x}

\newcommand{\fds}{\Delta^f s}
\newcommand{\norm}[1]{\left\|#1\right\|}
\newcommand{\Norm}[1]{\left\|#1\right\|}
\newcommand{\abs}[1]{\left|#1\right|}

\newcommand{\Pstar}{P_*(\kappa)}
\DeclareMathOperator{\diag}{diag}

\spnewtheorem{assumption}{Assumption}{\bfseries}{\rmfamily}

\newcommand{\probM}{(\hyperref[prob:M]{M})}

\newcommand{\probQ}{(\hyperref[prob:Q]{Q})}
\newcommand{\probPone}{(\hyperref[prob:P1]{P1})}
\newcommand{\probPtwo}{(\hyperref[prob:P2]{P2})}
\newcommand{\probPthree}{(\hyperref[prob:P3]{P3})}

\graphicspath{{figures/}}

\begin{document}

	\title{Unified Infeasible Interior-Point Methods for {$P_*(\kappa)$}-Linear Complementarity Problems via Algebraically Equivalent Transformations}
	\titlerunning{Unified AET-Based Infeasible IPM for $P_*(\kappa)$-LCP}
	
	\author{Jongkyu Lee \and Sangwoon Yun}
	
	\institute{Jongkyu Lee \at
		Department of Mathematics Education, Sungkyunkwan University \\
		25-2, Sungkyunkwan-ro, Jongno-gu, Seoul 03063, South Korea \\
		\email{jklee2792@gmail.com}
		\and
		Sangwoon Yun, Corresponding author \at
		Department of Mathematics Education, Sungkyunkwan University \\
		25-2, Sungkyunkwan-ro, Jongno-gu, Seoul 03063, South Korea \\
		\email{yswmathedu@skku.edu}
	}

	\date{Received: date / Accepted: date}
	
	\maketitle
	
	\begin{abstract}
		We propose a full-Newton step infeasible interior-point method (IIPM) for $\Pstar$-linear complementarity problems whose search directions are generated by the class of algebraically equivalent transformation (AET) functions introduced by Ill\'es et al.
		The feasibility step targets the next $\mu^+$-center, with the complementarity equation defining that center replaced by its AET form for any function $\varphi$ in the class.
		Combined with the $\Pstar$ scaling inequality of Kojima et al., the resulting analysis applies uniformly to the entire class, including AET functions whose induced kernels fall outside the self-regular, eligible, and self-concordant frameworks, and thereby provides a unified AET-based counterpart to the existing kernel function IIPM theory for $\Pstar$-LCPs.
		The proximity after the feasibility step is controlled directly through the pointwise AET conditions without invoking kernel function machinery.
		The resulting iteration complexity
		\begin{equation*}
			\mathcal{O}\!\left( (1 + \kappa)^2\, n\, \log \frac{\max\{(x^0)^T s^0, \|r^0\| \}}{\eps} \right)
		\end{equation*}
		holds uniformly across the entire AET class.
		Numerical experiments on several $\Pstar$ generators confirm that the empirical iteration counts scale with $n$, $\kappa$, and the accuracy parameter as predicted.
	\end{abstract}

	

	\section{Introduction}\label{sec:intro}
	
	Given $M \in \R^{n \times n}$ and $q \in \R^n$, the linear complementarity problem (LCP) is to find vectors $x, s \in \R^n$ such that
	\begin{equation}\label{eq:LCP}
		-Mx + s = q, \quad xs = 0, \quad x \ge 0, ~ s \ge 0,
	\end{equation}
	where $xs$ denotes the componentwise product of $x$ and $s$.
	The LCP subsumes linear optimization (LO) and convex quadratic optimization, and arises in mathematical optimization, equilibrium models, economics, engineering, and game theory \cite{cps09,kmny91}.
	A central tractable class is the class of $\Pstar$-matrices introduced by Kojima et al. \cite{kmny91};
	the case $\kappa = 0$ corresponds to monotone LCPs, and the union $P_* = \bigcup_{\kappa \ge 0} \Pstar$ coincides with the class of sufficient matrices \cite{v96}.
	Interior-point methods (IPMs) for $\Pstar$-LCPs therefore form a natural extension of primal-dual IPMs for LO and monotone complementarity problems.

	Among IPMs, infeasible variants (IIPMs) start from an arbitrary positive point and reduce residuals and complementarity simultaneously, which matters in practice since a strictly feasible initial point may be hard to obtain.
	For LO, Roos \cite{r06} proposed a full-Newton step IIPM whose main iteration consists of a feasibility step followed by a finite number of centering steps, avoiding line searches while retaining a polynomial iteration bound, a framework since extended in several directions \cite{ahk14,gmzbr10,mr07,rd18,r15}.	
	
	Several full-Newton step IIPMs have been proposed for $\Pstar$-LCPs.
	Zhu and Zhang \cite{zz14} obtained the iteration bound $\mathcal{O}((1+4\kappa)^{5/2}\, n \log(\max\{(x^0)^T s^0, \|r^0\|\}/\eps))$ using a feasibility step induced by a specific kernel function rather than the classical logarithmic barrier.
	Kheirfam and Haghighi \cite{kh18} attained $\mathcal{O}((1+2\kappa)^3\, n \log(\max\{(x^0)^T s^0, \|r^0\|\}/\eps))$ via a trigonometric kernel function.
	More recently, Lee et al. \cite{lcjc24} introduced a class of $(1/t)$-bound kernel functions containing the logarithmic and trigonometric kernels as special cases, yielding the iteration bound
	\begin{equation}\label{eq:intro-lcjc-bound}
		\mathcal{O}\!\left(
		(1 + 2\kappa)^2\, n\,
		\log \frac{\max\{(x^0)^T s^0, \|r^0\|\}}{\eps}
		\right),
	\end{equation}
	which is, to the best of our knowledge, the current best known iteration order for full-Newton step IIPMs in this setting.
	The analyses in \cite{kh18,lcjc24,zz14} are nevertheless tied to a prescribed kernel function: the feasibility step is generated as the negative gradient of a chosen barrier in scaled space, and the proximity bounds are derived from the analytic properties of that barrier.
	
	A different perspective on search direction construction is provided by the algebraically equivalent transformation (AET) technique proposed by Darvay \cite{d03}, which applies a continuously differentiable monotone function $\varphi$ to the nonlinear equation defining the central path.
	For the complementarity equation $xs = \mu e$, this gives
	\begin{equation}\label{eq:intro-aet}
		\varphi \left({xs}/{\mu}\right) = \varphi(e),
	\end{equation}
	and Newton's method applied to the transformed system yields a search direction that may differ from the classical one;
	the identity $\varphi(t) = t$ recovers the usual direction, while choices such as $\varphi(t) = \sqrt{t}$ and $\varphi(t) = t - \sqrt{t}$ produce different directions \cite{d03,dpt16}.
	AET-based IPMs have since been developed for LO and for several complementarity settings, including $\Pstar$-LCPs \cite{dipr20,dir22,kh16}.
	
	Recently, Ill\'es et al. \cite{irt23} introduced a new class of AET functions and gave a unified complexity analysis for feasible short step IPMs for $\Pstar$-LCPs.
	Their class is characterized by three pointwise conditions on $\varphi$ and an auxiliary function, and contains transformations whose induced kernel functions are neither self-regular, eligible, nor self-concordant, placing them outside the classical kernel function frameworks of Peng et al. \cite{prt02} and Bai et al. \cite{bgr04}.
	However, the framework of \cite{irt23} is restricted to feasible algorithms and does not cover infeasible full-Newton methods.

	The present paper closes this gap by developing a full-Newton step IIPM for $\Pstar$-LCPs whose search directions are derived from the AET class of \cite{irt23}.
	As in the Roos-type infeasible framework \cite{gmzbr10,r06}, each main iteration consists of a feasibility step followed by a bounded number of centering steps.
	The key structural difference from \cite{kh18,lcjc24,zz14} is that the feasibility equation is replaced by \eqref{eq:intro-aet}, and the resulting Newton system is analyzed uniformly for every AET function in the class, rather than separately for each kernel.
	
	The main technical point is the control of the proximity after the feasibility step.
	After a suitable scaling and decomposition of the infeasible Newton directions, the feasibility step iterate satisfies $(v^f)^2 = e + w,$ where $w$ collects the second-order and infeasibility terms.
	The pointwise conditions defining the AET class then yield a direct estimate of the transformed proximity in terms of $\|w\|$, without invoking kernel function machinery.
	This estimate, combined with the $\Pstar$ scaling inequality of Kojima et al. \cite{kmny91}, guarantees strict feasibility of the full-Newton step, entrance into the quadratic convergence region with respect to the next $\mu^+$-center, and a bounded number of centering steps.
	
	Under the parameter choices specified below, the proposed algorithm attains the complexity $\mathcal{O}((1 + \kappa)^2 n \log(\max\{(x^0)^T s^0, \|r^0\|\}/\eps))$ uniformly across the entire AET function class of \cite{irt23}, which to the best of our knowledge is the first such bound in the infeasible full-Newton setting and provides a unified AET-based counterpart to the existing kernel function IIPM theory for $\Pstar$-LCPs.

	\paragraph{Contributions}
	The contributions of this work are fourfold.
	
	\emph{(C1) Unified infeasible analysis.}
	We give the first unified analysis of full-Newton step infeasible IPMs for $\Pstar$-LCPs that applies to the entire AET function class of Ill\'es et al. \cite{irt23}, including AET functions whose induced kernels lie outside the self-regular, eligible, and self-concordant classes.
	
	\emph{(C2) First infeasible guarantees across an expanded AET class.}
	Several AET functions acquire a complexity guarantee in the infeasible full-Newton setting for the first time.
	In Table \ref{tab:aet-examples} the functions $t - \sqrt{t}$, $t^2 - t + \sqrt{t}$, and $t^2 + \sqrt{t}$ are covered, and Table \ref{tab:aet-new} further enlarges the catalog with a parametric polynomial family $\varphi_k(t) = t^k + \sqrt{t}$ together with trigonometric, logarithmic, and exponential members.
	The same order $\mathcal{O}((1+\kappa)^2 n \log(\max\{(x^0)^T s^0, \|r^0\|\}/\eps))$ holds uniformly over the entire AET class, independently of the chosen function, and coincides with the current best known order of Lee et al.\ \cite{lcjc24} while improving the $\kappa$ dependence of \cite{kh18,zz14}.
	
	\emph{(C3) Infeasible proximity control through the AET conditions.}
	In the feasible case, the only task is to drive the iterate toward the center, and the pointwise AET conditions of \cite{irt23} already control this step.
	The infeasible case adds a second task, reducing the feasibility residual at the same time.
	Our contribution is to show that these same pointwise conditions also handle the residual, keeping the iterate strictly feasible and inside the proximity neighborhood, so that no separate kernel function machinery is needed.
	
	\emph{(C4) Quantitative empirical verification.}
	Numerical experiments confirm the predicted bound, with the empirical $n$- and $\kappa$-scaling, the $\log(1/\eps)$ factor with its $(1+\kappa)^2 n$ prefactor, and the per-kernel prefactor $c_1^2 c_2/\sqrt{1-\xi^2}$ all matching the theory, the $\kappa$-rate verified on three structurally different $\Pstar$ generators constructed by V\"aliaho's exact handicap formula \cite{v97}.

	\paragraph{Organization of the paper}
	The remainder of the paper is organized as follows.
	Section \ref{sec:prelim} fixes notation and recalls the $\Pstar$ class, the AET technique, and the AET function class of Ill\'es et al.
	Section \ref{sec:algorithm} introduces the perturbed problems and states Algorithm \ref{alg:main}.
	Section \ref{sec:analysis} carries out the per-iteration analysis of the feasibility step.
	Section \ref{sec:complexity} resolves the default parameter choice and proves the iteration complexity theorem.
	Section \ref{sec:numerical} reports numerical experiments.
	Section \ref{sec:conclusion} offers concluding remarks and discusses future directions.
	
	\paragraph{Notations}
	
	Let $\R_+^n$ denote the positive orthant of $\R^n$.
	For $u, v \in \R^n$, the inequalities $u \ge v$ and $u > v$ are understood componentwise.
	The Hadamard product $uv$ denotes the vector with components $u_iv_i$, and the notations $u/v$, $u^2$, $\sqrt{u}$, and $f(u)$ for $f \colon \R_+ \to \R$ are understood componentwise.
	We write $e$ for the all-ones vector, $e_i$ for the $i$-th standard unit vector, and $\norm{\cdot}$ for the Euclidean norm.
	A capital letter denotes the diagonal matrix formed from the corresponding lowercase vector, so that $X = \diag(x)$, $S = \diag(s)$, and $V = \diag(v)$.
	The constants $c_1, c_2, c_3 \in \R_+$ associated with the AET function $\varphi$ are as in Definition \ref{def:AET-class} below.
	
	\section{Preliminaries}\label{sec:prelim}

	This section introduces notation, recalls the $\Pstar$ class, and summarizes the AET technique together with the function class of \cite{irt23} on which our analysis rests.

	\begin{definition}[Kojima et al. \cite{kmny91}]
		Let $\kappa \ge 0$.
		A matrix $M \in \R^{n\times n}$ is a $P_*(\kappa)$-matrix if for all $x \in \R^n$,
		\begin{equation*}
			(1 + 4\kappa) \sum_{i \in I_+(x)} x_i (Mx)_i + \sum_{i \in I_-(x)} x_i (Mx)_i \ge 0,
		\end{equation*}
		where $I_+(x) = \{i \colon x_i (Mx)_i > 0\}$ and $I_-(x) = \{i \colon x_i (Mx)_i < 0\}$.
		The handicap of $M$ is $\hatkappa(M) := \inf\{\kappa \ge 0 \colon M \in P_*(\kappa)\}$.
	\end{definition}
	
	The class $P_* := \bigcup_{\kappa \ge 0} P_*(\kappa)$ coincides with the class of sufficient matrices \cite{v96}.
	Throughout, we assume $M \in \Pstar$ with $\kappa$ known, and that $(M, q)$ admits a strictly complementary solution.

	The following inequality is the basic estimate underlying the analysis of scaled directions in IPMs for $\Pstar$-LCPs.
	\begin{lemma}[\protect{\cite[Lemma 3.4]{kmny91}}]\label{lem:Pstar-bound}
		Let $M \in \Pstar$ and let $u, w \in \R^n$ satisfy $w = M u$. Then
		\begin{equation*}
			\norm{u - w}^2 \le (1 + 4\kappa) \norm{u + w}^2.
		\end{equation*}
	\end{lemma}

	\subsection{The AET technique}
	
	After the standard parametrization, the central path system for the $\Pstar$-LCP is given by
	\begin{equation}\label{eq:CP}
		-Mx + s = q, \quad xs = \mu e, \quad x, s > 0,~ \mu > 0.
	\end{equation}
	For each $\mu > 0$, the system \eqref{eq:CP} admits a unique solution $(x(\mu), s(\mu))$, called the $\mu$-center. 
	The family $ \{(x(\mu), s(\mu)) \colon \mu > 0\}$ is called the central path.

	Let $\varphi \colon (\xi, \infty) \to \R$, with $\xi \in [0,\sqrt{5/6})$, be continuously differentiable, monotonically increasing, and invertible.
	The AET technique of Darvay \cite{d03} replaces the second equation in \eqref{eq:CP} with $\varphi(xs/\mu) = \varphi(e)$.
	Newton's method applied to this modified system yields the search direction system
	\begin{equation}\label{eq:Newton-AET}
		-M\Delta x + \Delta s = 0, \quad
		S \Delta x + X \Delta s = a_\varphi,
	\end{equation}
	where
	\begin{equation*}
		a_\varphi = \mu \cdot \frac{\varphi(e) - \varphi(xs/\mu)}{\varphi'(xs/\mu)}.
	\end{equation*}
	
	For scaling, we adopt the standard notation
	\begin{equation*}
		v := \sqrt{\frac{xs}{\mu}}, \quad d := \sqrt{\frac{x}{s}}, \quad d_x := \frac{v \Delta x}{x} = \frac{\Delta x}{\sqrt{\mu}\,d}, \quad d_s := \frac{v \Delta s}{s} = \frac{d\,\Delta s}{\sqrt{\mu}},
	\end{equation*}
	so that $\Delta x = \sqrt{\mu}\, D d_x$ and $\Delta s = \sqrt{\mu}\, D^{-1} d_s$, where $D := \diag(d)$.
	Substituting into the first equation of \eqref{eq:Newton-AET} yields $-M\sqrt{\mu} D d_x + \sqrt{\mu} D^{-1} d_s = 0.$
	Multiplying by $D$ on the left and dividing by $\sqrt{\mu}$ gives
	\begin{equation}\label{eq:scaled-Newton}
		-\bar M d_x + d_s = 0, \quad d_x + d_s = p_v,
	\end{equation}
	with
	\begin{equation*}
		p_v := \frac{\varphi(e) - \varphi(v^2)}{v\, \varphi'(v^2)},
		\quad \bar M := D M D.
	\end{equation*}
	Note that $\bar M = D M D$ is a congruence transformation of $M$ rather than a similarity transform, and this distinction is essential.
	By \cite[Theorem 3.5]{kmny91}, the class $\Pstar$ is preserved by congruence transformations $M \mapsto D M D$ with positive diagonal $D$, and the handicap is preserved as well.
	Hence $M \in \Pstar$ implies $\bar M \in \Pstar$ with the same $\kappa$.

	\subsection{The AET function class of Ill\'es et al.}\label{ssec:aet-class}
	
	We recall the AET function class introduced by Ill\'es et al. \cite{irt23}, which will be assumed throughout the analysis.
	Define $f \colon (\xi, \infty) \to \R$ by
	\begin{equation}\label{eq:f-def}
		f(t) := \frac{\varphi(1) - \varphi(t^2)}{t \varphi'(t^2)},
	\end{equation}
	so that $p_{v,i} = f(v_i)$ componentwise, and define $h \colon (\xi, \infty) \to \R$ by
	\begin{equation}\label{eq:h-def}
		h(t) := \frac{4(1 - t^2 - tf(t))}{f(t)^2} \quad \text{for } t \ne 1, \text{ extended by continuity at } t = 1.
	\end{equation}
	
	\begin{definition}[\protect{\cite[Definition 2.4 and Proposition 2.1]{irt23}}]\label{def:AET-class}
		Let $\varphi \colon (\xi, \infty) \to \R$ be a continuously differentiable, invertible function with $\varphi'(t) > 0$ for all $t > \xi$, where $ \xi \in [0,1)$, and let $f$ be defined by \eqref{eq:f-def}.
		The function $\varphi$ belongs to the class of AET functions with bounded proportional growth rate if there exist constants $c_1, c_2, c_3 \in \R_+$ such that, for all $t > \xi$,
		\begin{description}
			\item[\textnormal{(AET\,1)}] $\displaystyle \abs{\frac{f(t)}{2(1-t^2)}} \le c_1$;
			\item[\textnormal{(AET\,2)}] $\displaystyle \abs{\frac{4(1-t^2 - tf(t))}{f(t)^2}} \le c_2$;
			\item[\textnormal{(AET\,3)}] $\displaystyle tf(t) - c_3 \frac{f(t)^2}{4} \le 1 - t^2 \le tf(t) + \frac{f(t)^2}{4}$.
		\end{description}
	\end{definition}
	
	\begin{assumption}[Standing assumption on $\xi$]\label{ass:xi}
		Throughout the paper, the AET function $\varphi$ in Definition \ref{def:AET-class} is assumed to satisfy the additional restriction $\xi \in [0,\sqrt{5/6})$ on the left endpoint of its domain.
	\end{assumption}
	\begin{remark}\label{rem:xi-source}
		The bound $\xi < \sqrt{5/6}$ originates from the proximity analysis of Section \ref{sec:complexity}.
		The proof of Proposition \ref{prop:defaults} requires $1/(2L) < 1-\xi^2$, which in the worst case $L = 3$ is the inequality $1-\xi^2 > 1/6$.
		The AET functions listed in Tables \ref{tab:aet-examples} and~\ref{tab:aet-new} all admit $\xi \le 0.7$, hence $\xi \in [0, \sqrt{5/6})$, so Assumption \ref{ass:xi} is nonrestrictive in practice.
	\end{remark}

	The AET class of Definition~\ref{def:AET-class} is broad.
	It contains both classical AET functions and transformations whose induced kernels lie outside the standard kernel function frameworks of \cite{bgr04,prt02}.
	Table \ref{tab:aet-examples} summarizes the five representative members catalogued in \cite[Table 2]{irt23}.

	\begin{table}[htbp]
		\centering
		\captionsetup{width=\textwidth}
		\caption{Representative members of the AET function class from \cite[Table 2]{irt23}.}\label{tab:aet-examples}
		\begin{tabular}{llcl}
			\hline
			$\varphi(t)$ & Origin & $\xi$ & Kernel class \\
			\hline
			$t$                  & classical \cite{kmny91,r06}  & $0.25$ & self-regular, eligible \\
			$\sqrt{t}$           & Darvay \cite{d03}             & $0$    & self-regular, eligible \\
			$t-\sqrt{t}$         & Darvay et al.\ \cite{dpt16}   & $0.7$  & eligible, not self-regular \\
			$t^2 - t + \sqrt{t}$ & Ill\'es et al.\ \cite{irt23}  & $0$    & neither self-regular nor eligible \\
			$t^2 + \sqrt{t}$     & Ill\'es et al.\ \cite{irt23}  & $0$    & neither self-regular nor eligible \\
			\hline
		\end{tabular}
	\end{table}	
	
	The last two rows make the scope of the class concrete.
	For these $\varphi$ the existing kernel function complexity theory \cite{bgr04,prt02} does not apply, yet AET\,1--3 still hold.
	This is exactly where the AET formulation outstrips the classical kernel approach.
	We complement this catalog with a parametric family and four further members, summarized in Table \ref{tab:aet-new}.
	The polynomial family $\varphi_k(t) = t^k + \sqrt{t}$, $2 \le k \le 5$, recovers $t^2 + \sqrt{t}$ of \cite{irt23} at $k = 2$ and yields new members with $c_1 = 2$ and $c_2 = c_3 = 4k(k-1)$, not tight at $k=2$ where the sharper $c_2 = 6$ of \cite{irt23} is used in Section \ref{ssec:exp4}.
	The trigonometric, logarithmic, and exponential entries extend the class to transcendental terms, and the final entry $\varphi(t) = \sqrt{t} + t/4$ has the smallest constants in the table.

	\begin{table}[htbp]
		\centering
		\captionsetup{width=\textwidth}
		\caption{New families of AET functions introduced in this paper, with admissible constants for AET\,1--3.}
		\label{tab:aet-new}
		\begin{tabular}{lcccc}
			\hline
			$\varphi(t)$ & $\xi$ & $c_1$ & $c_2$ & $c_3$ \\
			\hline
			$t^k + \sqrt{t}$,\quad $2 \le k \le 5$ & $0$ & $2$           & $4k(k-1)$ & $4k(k-1)$ \\
			$t^2 - \cos t + \sqrt{t}$              & $0$ & $3 - \cos 1$  & $8$       & $8$ \\
			$t^2 + \log(1+t) + \sqrt{t}$           & $0$ & $2 + \log 2$  & $8$       & $8$ \\
			$t^2 + (1 - e^{-t}) + \sqrt{t}$        & $0$ & $3 - 1/e$     & $8$       & $8$ \\
			$\sqrt{t} + t/4$                       & $0$ & $5/4$         & $1$       & $1$ \\
			\hline
		\end{tabular}
	\end{table}

	\begin{proposition}\label{prop:aet-new}
		Each function $\varphi$ in Table \ref{tab:aet-new} is continuously differentiable, strictly increasing on $(0,\infty)$, and belongs to the AET class of Definition \ref{def:AET-class} with $\xi = 0$ and the tabulated admissible constants $c_1, c_2, c_3$.
	\end{proposition}
	
	\begin{proof}
		Each entry of Table~\ref{tab:aet-new} is continuously differentiable, strictly increasing on $(0,\infty)$, and satisfies AET\,1--3 with the corresponding constants.
		This is verified by direct computation in Appendix~\ref{app:aet-new}.
		\qed
	\end{proof}
	
	The following lemma, an immediate restatement of AET\,1--3, is central to our analysis.	
	
	\begin{lemma}\label{lem:AET-identities}
		Let $\varphi$ satisfy AET\,1--3, with $h$ defined in \eqref{eq:h-def}.
		Then for any $v > \xi e$ in $\R^n$,
		\begin{equation}
			e - v^2 - v p_v = \frac{h(v) p_v^2}{4}, \quad \norm{h(v)}_\infty \le c_2, \label{eq:AET-h}
		\end{equation}
		and the componentwise inequalities
		\begin{align}
			\abs{p_v} &\le 2 c_1 \abs{e - v^2}, \label{eq:AET-pointwise}\\
			v p_v - c_3 \frac{p_v^2}{4} &\le e - v^2 \le v p_v + \frac{p_v^2}{4} \label{eq:AET-sandwich}
		\end{align}
		hold.
	\end{lemma}

	\begin{proof}
		The three statements are direct rewrites of AET\,1--3 using $p_{v,i} = f(v_i)$ componentwise.
		
		For \eqref{eq:AET-h}, by definition of $h$,
		\begin{equation*}
			\frac{h(v_i) \, p_{v,i}^2}{4} = \frac{4(1 - v_i^2 - v_i f(v_i))}{f(v_i)^2} \cdot \frac{f(v_i)^2}{4} = 1 - v_i^2 - v_i p_{v,i},
		\end{equation*}
		which is the componentwise form of $e - v^2 - v p_v = h(v) p_v^2/4$.
		The bound $\norm{h(v)}_\infty \le c_2$ is AET\,2 applied at each $v_i > \xi$.
		
		Inequality \eqref{eq:AET-pointwise} is AET\,1 rewritten as $\abs{f(t)} \le 2c_1 \abs{1 - t^2}$ and applied at $t = v_i$.
		Inequality \eqref{eq:AET-sandwich} is AET\,3 applied at $t = v_i$.
		See also \cite[Proposition 2.1, Remark 2.4]{irt23}. 
		This completes the proof.
		\qed
	\end{proof}

	We define the proximity to the $\mu$-center as in \cite{irt23}:
	\begin{equation*}
		\delta(x, s; \mu) := \delta(v) := \frac{\norm{p_v}}{2}.
	\end{equation*}

	\section{The unified IIPM}\label{sec:algorithm}

	We introduce a one-parameter family of perturbed problems, the feasibility and centering steps forming one main iteration, stated as Algorithm \ref{alg:main}.
	The feasibility step is a $\mu^+$ targeting infeasible Newton step in the spirit of \cite{gmzbr10} and the centering step is the feasible AET full-Newton step of \cite[Section 3]{irt23}, with $\varphi$ entering only through the AET right-hand side that AET\,1--3 control uniformly.

	\subsection{Perturbed problems}
	
	Following Gu et al. \cite{gmzbr10} and Roos \cite{r06}, we introduce a one-parameter family of perturbed problems.
	Choose
	\begin{equation*}
		x^0 = s^0 = \zeta e, \quad \mu^0 = \zeta^2,
	\end{equation*}
	where $\zeta > 0$ is such that $\norm{x^* + s^*}_\infty \le \zeta$ for some solution $(x^*, s^*)$ of \eqref{eq:LCP}.
	The initial residual is
	\begin{equation}\label{eq:r0}
		r^0 := -M x^0 + s^0 - q.
	\end{equation}
	For $\nu \in (0, 1]$ we consider the perturbed feasibility system
	\begin{equation}\label{eq:perturbed}
		-Mx + s = q + \nu r^0, \quad x, s \ge 0,
	\end{equation}
	and the corresponding central path system, with $\mu = \nu \mu^0 = \nu \zeta^2$:
	\begin{equation}\label{eq:perturbed-CP}
		-Mx + s = q + \nu r^0, \quad x, s > 0, \quad xs = \mu e.
	\end{equation}
	We denote the unique solution of \eqref{eq:perturbed-CP}, when it exists, by $(x(\nu), s(\nu))$.
	The choice $\nu = 1$ yields the strictly feasible iterate $(x^0, s^0)$, with $\delta(x^0, s^0; \mu^0) = 0$.
	
	The standard reduction (cf.\ \cite[Lemma 3.1]{r06} for LO, \cite{mzp11} for $\Pstar$-LCP) shows that \eqref{eq:LCP} has a solution if and only if \eqref{eq:perturbed-CP} has a solution for every $\nu \in (0,1]$.
	
	\subsection{The feasibility step}
	
	Let $(x, s)$ be the current iterate strictly feasible for the perturbed problem at level $\nu$, with $\mu = \nu \mu^0$ and $\delta(v) \le \tau$, where $v = \sqrt{xs/\mu}$.
	We reduce $\nu$ to $\nu^+ = (1-\theta)\nu$, set $\mu^+ = (1-\theta)\mu$, and seek displacements $\fdx, \fds$ such that the new iterate $(x^f, s^f) := (x + \fdx, s + \fds)$ is strictly feasible for the perturbed problem at level $\nu^+$ and lies within the quadratic convergence region of the $\mu^+$-center.
	
	The first equation comes from feasibility:
	\begin{equation}\label{eq:fstep-feas}
		-M \fdx + \fds = -\theta \nu r^0.
	\end{equation}
	For the second equation, we follow Gu et al. \cite{gmzbr10}: instead of the centering equation $S \fdx + X \fds = \mu e - xs$ used by Roos \cite{r06}, we target the $\mu^+$-center directly through the AET modified equation
	\begin{equation}\label{eq:fstep-cent}
		S \fdx + X \fds = a_\varphi^+, \quad
		a_\varphi^+ := \mu^+ \cdot \frac{\varphi(e) - \varphi(xs/\mu^+)}{\varphi'(xs/\mu^+)}.
	\end{equation}

	\begin{remark}
		For $\varphi(t)=t$ this reduces to $S\fdx + X\fds = \mu^+ e - xs$, the feasibility step of \cite{gmzbr10}, and for $\varphi(t)=\sqrt{t}$ an analogous reduction recovers the IIPM of \cite{ahk14}, except that we target $\mu^+$ rather than $\mu$.	
	\end{remark}

	Define the auxiliary scaled variable
	\begin{equation*}
		\barv := \frac{v}{\sqrt{1-\theta}} = \sqrt{\frac{xs}{\mu^+}},
		\quad
		v^f := \sqrt{\frac{x^f s^f}{\mu^+}},
	\end{equation*}
	and the scaled feasibility step directions
	\begin{equation*}
		\dxf := \frac{\barv \, \fdx}{x}, \quad \dsf := \frac{\barv \, \fds}{s}.
	\end{equation*}
	A direct computation, using $\fdx = \sqrt{\mu^+} D \dxf$ and $\fds = \sqrt{\mu^+} D^{-1} \dsf$ where $D := \diag(\sqrt{x/s})$, together with $\Delta^f x \, \Delta^f s = \mu^+ \dxf \dsf$ and $a_\varphi^+/\mu^+ = \barv p_{\barv}$, yields
	\begin{equation}\label{eq:fstep-scaled}
		-\bar M \dxf + \dsf = -\frac{\theta \nu \, D r^0}{\sqrt{\mu^+}}, 
		\quad
		\dxf + \dsf = p_{\barv},
	\end{equation}
	where 
	\begin{equation*}
		\bar M := D M D, \quad p_{\barv} := \frac{\varphi(e) - \varphi(\barv^2)}{\barv\, \varphi'(\barv^2)}.
	\end{equation*}
	Since $M \in \Pstar$, the scaled matrix $\bar M = D M D$ also lies in $\Pstar$ with the same handicap, a standard property of $\Pstar$-matrices \cite[Theorem 3.5]{kmny91}.
	The $\Pstar$ property of $\bar M$ implies that the linear system \eqref{eq:fstep-scaled} has a unique solution $(\dxf, \dsf)$ for any right-hand side, as shown in \cite[Lemma 3.4]{kmny91}.
	
	\subsection{The centering step}
	
	After the feasibility step we obtain $(x^f, s^f)$, with $\mu$ updated to $\mu^+$ and $\nu$ to $\nu^+$.
	To bring the iterate close to the $\mu^+$-center of the new perturbed problem, we apply $K$ centering steps. 
	The centering step is identical to the feasible full-Newton step analyzed in \cite[Section 3]{irt23}; we use their analysis without modification.
	The number $K$ is chosen so that $\delta(x^+, s^+; \mu^+) \le \tau$ holds at the end.

	\begin{algorithm}
		\caption{Unified full-Newton step IIPM for $\Pstar$-LCP based on AET\,1--3}\label{alg:main}
		\begin{algorithmic}[1]
			\Require accuracy $\eps > 0$; $\varphi$ satisfying AET\,1--3 with $c_1, c_2, c_3 \ge 1$; update parameter $\theta \in (0,1)$; threshold $\tau > 0$; bound $\zeta > 0$ on $\norm{x^*+s^*}_\infty$; bound $\kappa$ on $\hatkappa(M)$
			\State $x \gets \zeta e$, $s \gets \zeta e$, $\mu \gets \zeta^2$, $\nu \gets 1$
			\While{$\max\{x^Ts,\, \norm{-Mx + s - q}\} > \eps$}
			\State $\mu^+ \gets (1-\theta)\mu$ and $\nu^+ \gets (1-\theta)\nu$
			\State solve \eqref{eq:fstep-scaled} with $\mu^+$ for $(\dxf, \dsf)$ \Comment{Feasibility step}
			\State $(x, s) \gets (x+\sqrt{\mu^+}\,D\,\dxf, s+\sqrt{\mu^+}\,D^{-1}\,\dsf)$
			\State $\mu \gets \mu^+$, $\nu \gets \nu^+$
			\While{$\delta(x, s; \mu) > \tau$} \Comment{Centering step}
			\State solve \eqref{eq:scaled-Newton} for $(d_x, d_s)$
			\State $(x, s) \gets (x + \sqrt{\mu}\,D\,d_x, s + \sqrt{\mu}\,D^{-1}\,d_s)$
			\EndWhile
			\EndWhile
		\end{algorithmic}
	\end{algorithm}

	\section{Analysis of the feasibility step}\label{sec:analysis}
	
	This section establishes the per-iteration estimates used in Section \ref{sec:complexity}.
	A main iteration is a full-Newton feasibility step followed by a short centering loop.
	For the feasibility step we verify strict positivity (Lemma \ref{lem:feasibility}), bound the proximity $\delta(v^f)$ via $w := \dxf\dsf - h(\barv)p_{\barv}^2/4$ (Lemmas \ref{lem:proximity}, \ref{lem:w-bound}, Corollary \ref{cor:quadconv}), and develop the auxiliary and decomposition bounds controlling $\norm{\dxf}^2+\norm{\dsf}^2$ (Sections \ref{ssec:aux}, \ref{ssec:dxds-derivation}, Lemma \ref{lem:barv-delta}).
	For the centering loop, the quadratic contraction of \cite{irt23} (Lemma \ref{lem:contraction}) reaches the $\tau$-neighborhood in $\mathcal{O}(\log\log(1/(L\tau)))$ steps (Lemma \ref{lem:centering}).

	All bounds hold uniformly for every $\varphi$ satisfying AET\,1--3.
	
	We now analyze one main iteration.
	Let $(x, s)$ be the iterate at the start, with $\delta(v) \le \tau$ where $v = \sqrt{xs/\mu}$.
	Set $\barv = v/\sqrt{1-\theta}$.
	
	\subsection{Feasibility of the full-Newton step}
	
	\begin{lemma}[Strict feasibility]\label{lem:feasibility}
		Let $\varphi$ satisfy AET\,3 and let $(\dxf, \dsf)$ be the solution of \eqref{eq:fstep-scaled}.
		If
		\begin{equation}\label{eq:feas-cond}
			\norm{\dxf \dsf}_\infty < 1 - \frac{\norm{p_{\barv}}_\infty^2}{4},
		\end{equation}
		then $x^f > 0$ and $s^f > 0$.
	\end{lemma}
	
	\begin{proof}
		Introduce a step length $\alpha \in [0, 1]$ and define $x^\alpha := x + \alpha \fdx$, $s^\alpha := s + \alpha \fds$.
		We have $x^0 = x > 0$, $s^0 = s > 0$.
		Computing $x^\alpha s^\alpha$, then dividing by $\mu^+$:
		\begin{align}
			\frac{x^\alpha s^\alpha}{\mu^+}
			&= \frac{xs}{\mu^+} + \alpha \frac{S\fdx + X\fds}{\mu^+} + \alpha^2 \frac{\fdx \fds}{\mu^+} \notag\\
			&= \barv^2 + \alpha \barv p_{\barv} + \alpha^2 \dxf \dsf \notag\\
			&= (1-\alpha) \barv^2 + \alpha \left(\barv^2 + \barv p_{\barv}\right) + \alpha^2 \dxf \dsf. \label{eq:xa-sa}
		\end{align}

		By the upper inequality in \eqref{eq:AET-sandwich} applied componentwise to $\barv$, $\barv^2 + \barv p_{\barv} \ge e - p_{\barv}^2/4$.
		Substituting this and using $\alpha \le 1$, we bound the right-hand side of \eqref{eq:xa-sa} at index $i$ below by the quadratic

		\begin{equation*}
			g_i(\alpha) := (1-\alpha)\barv_i^2 + \alpha\!\left(1 - \frac{p_{\barv,i}^2}{4}\right) + \alpha^2 (\dxf \dsf)_i.
		\end{equation*}

		At $\alpha = 0$, $g_i(0) = \barv_i^2 > 0$, and at $\alpha = 1$, hypothesis \eqref{eq:feas-cond} gives $g_i(1) = 1 - p_{\barv,i}^2/4 + (\dxf \dsf)_i > 0$.
		If $(\dxf \dsf)_i \ge 0$, then $g_i$ is convex and dropping the nonnegative $\alpha^2$ term leaves the linear interpolation between $\barv_i^2 > 0$ and $1 - p_{\barv,i}^2/4 > (\dxf \dsf)_i \ge 0$, so $g_i(\alpha) > 0$.
		If $(\dxf \dsf)_i < 0$, then $g_i$ is concave and its minimum on $[0,1]$ is attained at an endpoint, both of which are positive.
		In either case $g_i(\alpha) > 0$ on $[0,1]$, so $x^\alpha s^\alpha > 0$ throughout.
		Combined with continuity and the linear dependence of $x^\alpha, s^\alpha$ on $\alpha$, this rules out sign changes, so $x^\alpha, s^\alpha > 0$ for all $\alpha \in [0,1]$, and $\alpha = 1$ proves the lemma.\qed
	\end{proof}

	\subsection{Proximity bound after the feasibility step}
	
	\begin{lemma}[Proximity bound]\label{lem:proximity}
		Let $\varphi$ satisfy AET\,1--3, with $h$ defined in \eqref{eq:h-def}.
		Define
		\begin{equation}\label{eq:w-def}
			w := \dxf \dsf - \frac{h(\barv) p_{\barv}^2}{4}.
		\end{equation}
		Assume $\norm{w}_\infty < 1 - \xi^2$.
		Then, for $v^f = \sqrt{{x^f s^f}/{\mu^+}}$,
		\begin{equation*}
			(v^f)^2 = e + w,
		\end{equation*}
		with $v_i^f > \xi$ for every $i$, and consequently
		\begin{equation*}
			\delta(v^f) \le c_1 \norm{w}.
		\end{equation*}
	\end{lemma}

	\begin{proof}
		From \eqref{eq:xa-sa} with $\alpha = 1$, $(v^f)^2 = \barv^2 + \barv p_{\barv} + \dxf \dsf$, and the identity \eqref{eq:AET-h} of Lemma \ref{lem:AET-identities} gives $\barv^2 + \barv p_{\barv} = e - h(\barv) p_{\barv}^2/4$, so $(v^f)^2 = e + w$.
		Componentwise, $(v_i^f)^2 = 1 + w_i \ge 1 - \norm{w}_\infty > \xi^2$, so $v^f \in (\xi,\infty)^n$ and the pointwise estimate \eqref{eq:AET-pointwise} applies, giving $\abs{p_{v^f, i}} \le 2c_1\abs{1 - (v^f_i)^2} = 2c_1\abs{w_i}$.
		Hence $\delta(v^f) = \norm{p_{v^f}}/2 \le c_1\norm{w}$.
		This is the asserted proximity bound.
		\qed
	\end{proof}

	\subsection{Bound on $\norm{w}$}
	
	The bound on $\norm{w}$ requires a bound on $\norm{\dxf}^2 + \norm{\dsf}^2$.
	Since the feasibility system \eqref{eq:fstep-scaled} is inhomogeneous, Lemma \ref{lem:Pstar-bound} does not apply directly to $(\dxf, \dsf)$.
	In Section \ref{ssec:dxds-derivation}, we therefore introduce a splitting $(\dxf, \dsf) = (u_x, u_s) + (a, b)$, with $(a,b)$ homogeneous and $(u_x, u_s)$ absorbing the residual, apply the $\Pstar$ lemma to $(a, b)$, and reconstruct $(\dxf, \dsf)$.

	\begin{lemma}\label{lem:w-bound}
		Let $\varphi$ satisfy AET\,1--3, let $w$ be defined as in \eqref{eq:w-def}, and suppose
		\begin{equation}\label{eq:dxds-input}
			\|\dxf\|^2 + \|\dsf\|^2 \le R
		\end{equation}
		for some $R \ge 0$.
		Then
		\begin{align}
			\norm{\dxf \dsf} &\le \frac{R}{2}, \label{eq:dxds-bound}\\
			\Norm{\frac{h(\barv) p_{\barv}^2}{4}} &\le c_2 \delta(\barv)^2, \label{eq:beta-bound}\\
			\norm{w} &\le \frac{R}{2} + c_2 \delta(\barv)^2. \label{eq:w-final}
		\end{align}
	\end{lemma}
	
	\begin{proof}
		Applying Young's inequality $\abs{ab} \le (a^2+b^2)/2$ componentwise, followed by $\sum_i a_i^2 \le \bigl(\sum_i a_i\bigr)^2$ for nonnegative $a_i$, gives
		\begin{equation*}
			\norm{\dxf \dsf} \le \frac{\|\dxf\|^2 + \|\dsf\|^2}{2} \le \frac{R}{2}.
		\end{equation*}
		For \eqref{eq:beta-bound}, write $\beta_i := h(\barv_i) p_{\barv,i}^2/4$.
		The bound $\abs{h(\barv_i)} \le c_2$ from AET\,2 together with $\norm{p_{\barv}}_\infty \le \norm{p_{\barv}}$ gives $\norm{\beta} \le c_2\norm{p_{\barv}}^2/4 = c_2\delta(\barv)^2$, which is \eqref{eq:beta-bound}.
		Since $w = \dxf\dsf - \beta$, the triangle inequality with \eqref{eq:dxds-bound} and \eqref{eq:beta-bound} yields \eqref{eq:w-final}.
		This completes the proof.
		\qed
	\end{proof}

	Combining Lemma \ref{lem:proximity} and Lemma \ref{lem:w-bound}:
	
	\begin{corollary}[Proximity bound at the feasibility step]\label{cor:quadconv}
		Under the assumptions of Lemma \ref{lem:w-bound}, if in addition
		\begin{equation}\label{eq:quad-conv-cond}
			c_1\!\left(\frac{R}{2} + c_2\,\delta(\barv)^2\right) < 1 - \xi^2,
		\end{equation}
		then $\norm{w}_\infty < 1 - \xi^2$, $v^f$ is well-defined with $v^f \in (\xi,\infty)^n$, and
		\begin{equation*}
			\delta(v^f) \le c_1 \!\left( \frac{R}{2} + c_2 \delta(\barv)^2 \right).
		\end{equation*}
	\end{corollary}
	
	\begin{proof}
		By Lemma \ref{lem:w-bound}, $\norm{w} \le R/2 + c_2\,\delta(\barv)^2$.
		Combined with $c_1 \ge 1$ and \eqref{eq:quad-conv-cond}, this gives	$\norm{w}_\infty \le \norm{w} \le c_1\norm{w} < 1 - \xi^2$.
		Lemma \ref{lem:proximity} then yields $v^f \in (\xi,\infty)^n$ and $\delta(v^f) \le c_1\norm{w} \le c_1\left(R/2 + c_2\delta(\barv)^2\right)$.
		The corollary follows.
		\qed
	\end{proof}

	\subsection{Auxiliary bounds}\label{ssec:aux}
	The decomposition argument in Section \ref{ssec:dxds-derivation} relies on two auxiliary bounds: a bound on $e^T(x+s)$ (Lemma \ref{lem:iterate-bound}) and a bound on $\min_i v_i^2$ (Lemma \ref{lem:vmin}).
	For LO, \cite[Lemma 4.3]{gmzbr10} obtains $e^T(x+s) \le 2n\zeta$ via orthogonality.
	For $\Pstar$-LCP, the orthogonality is replaced by the $\Pstar$-inequality, yielding a slightly weaker constant.

	\begin{lemma}[Iterate bound]\label{lem:iterate-bound}
		Let $(x, s)$ be feasible for the perturbed problem \eqref{eq:perturbed} with $\nu \in (0,1]$, and suppose $x^Ts \le C\, n\mu$ for some constant $C \ge 1$, where $\mu = \nu\zeta^2$.
		Let $(x^*, s^*)$ be a strictly complementary solution of \eqref{eq:LCP} with $\norm{x^*+s^*}_\infty \le \zeta$, and let $(x^0, s^0) = (\zeta e, \zeta e)$.
		Then
		\begin{equation}\label{eq:iterate-bound}
			e^T(x+s) \le (1 + C)(1 + 4\kappa) \, n \zeta.
		\end{equation}
	\end{lemma}
	
	\begin{proof}
		Using \eqref{eq:r0}, \eqref{eq:perturbed}, and $-Mx^*+s^*=q$, the vectors $\hat x := x - \nu x^0 - (1-\nu)x^*$ and $\hat s := s - \nu s^0 - (1-\nu)s^*$ satisfy $\hat s = M\hat x$.
		Hence $\hat x^T\hat s = \hat x^T M\hat x \ge -4\kappa S_+$, where $S_+ := \sum_{i \in I_+(\hat x)} \hat x_i\hat s_i \ge 0$, by the $\Pstar$ property of $M$ applied to $\hat x$.
		Expanding $\hat x^T\hat s$ and using $(x^0)^Ts^0 = n\zeta^2$, $(x^*)^Ts^* = 0$, $x^Ts \le Cn\nu\zeta^2$, $x^Ts^*+s^Tx^* \ge 0$, and $e^T(x^*+s^*) \le n\zeta$ give
		\begin{equation}\label{eq:hat-upper}
			\hat x^T\hat s \le (1+C)n\nu\zeta^2 - \nu\zeta\, e^T(x+s).
		\end{equation}
		For each $i$, expanding $\hat x_i\hat s_i$, dropping the subtracted nonnegative terms, and using $x_i^*s_i^* = 0$ give the pointwise bound $\hat x_i\hat s_i \le x_is_i + \nu^2\zeta^2 + \nu(1-\nu)\zeta(x_i^*+s_i^*)$.
		Summing over $i$ and using $x^Ts \le Cn\nu\zeta^2$ and $e^T(x^*+s^*) \le n\zeta$ yield
		\begin{equation}\label{eq:S-plus}
			S_+ \le Cn\nu\zeta^2 + n\nu^2\zeta^2 + n\nu(1-\nu)\zeta^2 = (1+C)n\nu\zeta^2.
		\end{equation}
		Combining \eqref{eq:hat-upper}, \eqref{eq:S-plus}, and $\hat x^T\hat s \ge -4\kappa S_+$ give $(1+C)n\nu\zeta^2 - \nu\zeta\,e^T(x+s) \ge -4\kappa(1+C)n\nu\zeta^2$.
		Dividing by $\nu\zeta > 0$ yields \eqref{eq:iterate-bound}.
		This establishes the iterate bound.
		\qed
	\end{proof}

	\begin{lemma}\label{lem:vmin}
		Let $\varphi$ satisfy AET\,3 with constant $c_3 \ge 1$.
		For any $v > 0$,
		\begin{equation}\label{eq:vmin-bound}
			\min_i v_i^2 \ge 1 - 2 \norm{v}_\infty \delta(v) - \delta(v)^2,
		\end{equation}
		where $\norm{v}_\infty$ satisfies
		\begin{equation}\label{eq:vmax-bound}
			\norm{v}_\infty \le \delta(v) + \sqrt{1 + (c_3 + 1)\delta(v)^2}.
		\end{equation}
	\end{lemma}

	\begin{proof}
		The pointwise inequalities in \eqref{eq:AET-sandwich} give $v_i^2 \ge 1 - v_i p_{v,i} - p_{v,i}^2/4$ and $v_i^2 \le 1 - v_i p_{v,i} + c_3 p_{v,i}^2/4$.
		Taking the first at the index where $v_i^2$ is minimal and using $\norm{p_v}_\infty \le \norm{p_v} = 2\delta(v)$ gives $\min_i v_i^2 \ge 1 - 2\norm{v}_\infty\delta(v) - \delta(v)^2$, which is \eqref{eq:vmin-bound}.
		Taking the second at the index where $v_i^2$ is maximal gives $\norm{v}_\infty^2 \le 1 + 2\norm{v}_\infty\delta(v) + c_3\delta(v)^2$, and solving the quadratic in $\norm{v}_\infty$ yields \eqref{eq:vmax-bound}.
		This proves both bounds.
		\qed
	\end{proof}

	\begin{corollary}\label{cor:xs-bound}
		Let $\varphi$ satisfy AET\,3 with constant $c_3 \ge 1$, and let $v = \sqrt{xs/\mu}$ with $\delta(v) \le \tau$ and set $C_\nu := \big( \tau + \sqrt{1 + (c_3 + 1)\tau^2} \, \big)^2 .$
		Then $\norm{v}^2 \le C_\nu\, n$, and consequently $x^Ts \le C_\nu\, n\mu$.
	\end{corollary}
	\begin{proof}
		The bound \eqref{eq:vmax-bound} of Lemma \ref{lem:vmin} together with $\delta(v) \le \tau$ gives $\norm{v}_\infty^2 \le C_\nu$, since the right-hand side of \eqref{eq:vmax-bound} is increasing in $\delta(v)$.
		Hence $\norm{v}^2 \le n\norm{v}_\infty^2 \le C_\nu\, n$, and $x^Ts = \mu\norm{v}^2$ yields the claim.
		\qed
	\end{proof}

	\subsection{Direct bound on $\|\dxf\|^2 + \|\dsf\|^2$}\label{ssec:dxds-derivation}
	
	We derive an explicit bound on the right-hand side $R$ of \eqref{eq:dxds-input} using only the $\Pstar$ scaling lemma (Lemma \ref{lem:Pstar-bound}) and the structure of the feasibility step system \eqref{eq:fstep-scaled}.
	The argument proceeds via a decomposition that isolates the inhomogeneous part of \eqref{eq:fstep-scaled} into an explicit pair $(u_x, u_s)$, leaving a homogeneous residual $(a, b)$ to which Lemma \ref{lem:Pstar-bound} applies.

	\begin{lemma}[Decomposition]\label{lem:decomp}
		Define
		\begin{equation*}
			u_x := -\frac{\theta\nu}{\sqrt{\mu^+}}\, D^{-1} (x^0 - x^*)
			\quad\textrm{and}\quad
			u_s := -\frac{\theta\nu}{\sqrt{\mu^+}}\, D (s^0 - s^*)\, ,
		\end{equation*}
		where $D = \diag(\sqrt{x/s})$ and $(x^*, s^*)$ is an optimal solution of \eqref{eq:LCP}.
		Set $a := \dxf - u_x$ and $b := \dsf - u_s$.
		Then
		\begin{align}
			-\bar M a + b &= 0, \label{eq:ab-hom}\\
			a + b &= p_{\barv} - (u_x + u_s). \label{eq:ab-second}
		\end{align}
	\end{lemma}

	\begin{proof}
		By the definition \eqref{eq:r0} of $r^0$ and $-Mx^* + s^* = q$, we have $r^0 = -M(x^0 - x^*) + (s^0 - s^*)$, so a direct computation gives $-\bar M u_x + u_s = -(\theta\nu/\sqrt{\mu^+}) D[-M(x^0-x^*)+(s^0-s^*)] = -(\theta\nu/\sqrt{\mu^+}) D r^0$, which is the right-hand side of the first equation in \eqref{eq:fstep-scaled}.
		Subtracting yields \eqref{eq:ab-hom}, and $\dxf + \dsf = p_{\barv}$ gives $a + b = p_{\barv} - (u_x + u_s)$, establishing \eqref{eq:ab-second}.
		This proves the decomposition.
		\qed
	\end{proof}

	\begin{lemma}[$\Pstar$ inequality on the homogeneous part]\label{lem:ab-bound}
		With the notation of Lemma \ref{lem:decomp},
		\begin{equation}\label{eq:ab-bound}
			\norm{a}^2 + \norm{b}^2 \le 8(1+2\kappa)\, \delta(\barv)^2 + 4(1+2\kappa)\, (\norm{u_x}^2 + \norm{u_s}^2).
		\end{equation}
	\end{lemma}

	\begin{proof}
		By Lemma \ref{lem:Pstar-bound} applied with $u = a$, $w = b$, equation \eqref{eq:ab-hom} gives $\norm{a-b}^2 \le (1+4\kappa)\norm{a+b}^2$, hence $\norm{a}^2 + \norm{b}^2 = (\norm{a+b}^2 + \norm{a-b}^2)/2 \le (1+2\kappa)\norm{a+b}^2$.
		Substituting \eqref{eq:ab-second} and applying Young's inequality $\norm{x-y}^2 \le 2\norm{x}^2 + 2\norm{y}^2$ give $\norm{a}^2 + \norm{b}^2 \le 2(1+2\kappa)(\norm{p_{\barv}}^2 + \norm{u_x + u_s}^2)$.
		Expanding $\norm{u_x + u_s}^2$ and bounding the cross-term by $\abs{2u_x^T u_s} \le \norm{u_x}^2 + \norm{u_s}^2$ give $\norm{u_x + u_s}^2 \le 2(\norm{u_x}^2 + \norm{u_s}^2)$.
		Substituting and using $\norm{p_{\barv}}^2 = 4\delta(\barv)^2$ yield \eqref{eq:ab-bound}.
		This is the claimed estimate.
		\qed
	\end{proof}

	\begin{lemma}[Bound on $\norm{u_x}^2 + \norm{u_s}^2$]\label{lem:ux-us-bound}
		With the notation of Lemma \ref{lem:decomp}, if $\delta(v) \le \tau$ with $\tau$ small enough that Lemma \ref{lem:vmin} gives $\min_i v_i^2 \ge 1/2$, then
		\begin{equation}\label{eq:ux-us-final}
			\norm{u_x}^2 + \norm{u_s}^2 \le \frac{2(1+C_\nu)^2(1+4\kappa)^2\, n^2 \theta^2}{1-\theta}.
		\end{equation}
	\end{lemma}
	\begin{proof}
		The bounds $0 \le x^0 - x^* \le \zeta e$ and $0 \le s^0 - s^* \le \zeta e$, combined with $\mu^+ = (1-\theta)\nu \zeta^2$, give
		\begin{equation}\label{eq:ux-us-bound}
			\norm{u_x}^2 + \norm{u_s}^2
			\le
			\frac{\theta^2 \nu^2 \zeta^2}{\mu^+}\,
			e^T\!\left(\frac{x}{s} + \frac{s}{x}\right)
			=
			\frac{\theta^2 \nu}{1-\theta}\,
			e^T\!\left(\frac{x}{s} + \frac{s}{x}\right).
		\end{equation}
		
		Since $x, s \ge 0$ give $\sum_i (x_i^2+s_i^2) \le (e^T(x+s))^2$, the diagonal sum satisfies $e^T(x/s + s/x) = \sum_i (x_i^2+s_i^2)/(x_i s_i) \le (e^T(x+s))^2/(\mu \min_i v_i^2)$.
		By Corollary \ref{cor:xs-bound}, $\delta(v) \le \tau$ gives $x^Ts \le C_\nu n\mu$, so Lemma \ref{lem:iterate-bound} with $C = C_\nu$ gives $e^T(x+s) \le (1+C_\nu)(1+4\kappa)n\zeta$.
		Combining this with \eqref{eq:ux-us-bound}, $\min_i v_i^2 \ge 1/2$, and $\mu = \nu\zeta^2$ yields \eqref{eq:ux-us-final}.
		The bound follows.
		\qed
	\end{proof}

	\begin{lemma}[Direct bound on the scaled directions]\label{lem:dxds-bound}
		Under the hypotheses of Lemmas \ref{lem:decomp}--\ref{lem:ux-us-bound},
		\begin{equation}\label{eq:dxds-final}
			\norm{\dxf}^2 + \norm{\dsf}^2 \le 16(1+2\kappa)\, \delta(\barv)^2 + \frac{C_\kappa\, n^2 \theta^2}{1-\theta},
		\end{equation}
		with $C_\kappa := 4(1+C_\nu)^2(5 + 8 \kappa)(1+4\kappa)^2 .$	
	\end{lemma}

	\begin{proof}
		Since $\dxf = a + u_x$ and $\dsf = b + u_s$, Young's inequality $\norm{x+y}^2 \le 2\norm{x}^2 + 2\norm{y}^2$ followed by Lemma \ref{lem:ab-bound} gives $\norm{\dxf}^2 + \norm{\dsf}^2 \le 16(1+2\kappa)\delta(\barv)^2 + (8(1+2\kappa)+2)(\norm{u_x}^2 + \norm{u_s}^2)$.
		Applying Lemma \ref{lem:ux-us-bound} yields \eqref{eq:dxds-final}.
		This establishes the direct bound on the scaled directions.
		\qed
	\end{proof}

	\subsection{Estimate of $\delta(\barv)$ in terms of $\delta(v)$ and $\theta$}
	
	\begin{lemma}\label{lem:barv-delta}
		Let $\varphi$ satisfy AET\,1--2 with constants $c_1,c_2\ge 1$.
		For any $v>0$ and any $\theta\in(0,1)$, with
		$\barv:=v/\sqrt{1-\theta}$, one has
		\begin{equation}\label{eq:barv-delta}
			\delta(\barv) 
			\le 
			\frac{c_1}{1-\theta} \left( \theta \sqrt{n} + 2 \norm{v}_\infty \delta(v) + c_2 \delta(v)^2 \right).
		\end{equation}
	\end{lemma}
	
	\begin{proof}
		By the pointwise estimate \eqref{eq:AET-pointwise} applied at $\barv$, $2\delta(\barv) = \norm{p_{\barv}} \le 2c_1\norm{e - \barv^2}$.
		Since $\barv^2 = v^2/(1-\theta)$, we have $e - \barv^2 = (-\theta e + (e - v^2))/(1-\theta)$, so the triangle inequality gives $\norm{e - \barv^2} \le (\theta\sqrt n + \norm{e - v^2})/(1-\theta)$.
		The identity \eqref{eq:AET-h} gives $\norm{e - v^2} \le \norm{v}_\infty\norm{p_v} + \norm{h(v)p_v^2/4} \le 2\norm{v}_\infty\delta(v) + c_2\delta(v)^2$.
		Substituting back yields \eqref{eq:barv-delta}.
		This proves the estimate.
		\qed
	\end{proof}

	\subsection{Centering step proximity}
	
	The centering loop after the feasibility step consists of feasible full-Newton steps in the AET formulation, all targeting the $\mu^+$-center of the new perturbed problem.
	For this loop, we use the feasible-IPM contraction estimate of Ill\'es et al. \cite{irt23}.
	
	\begin{lemma}[Centering step contraction \protect{\cite[Lemma 3.2]{irt23}}]\label{lem:contraction}
		Let $\varphi$ satisfy AET\,1--3, and let $L := c_1 (c_2 + 2 + 4\kappa)$.
		If a feasible iterate $(x, s)$ satisfies $\delta(x, s; \mu) < \sqrt{(1-\xi^2)/(1+4\kappa)}$, then a single AET full-Newton step produces an iterate $(x^+, s^+)$ with
		\begin{equation*}
			\delta(x^+, s^+; \mu) \le L \, \delta(x, s; \mu)^2.
		\end{equation*}
	\end{lemma}

	\begin{lemma}[Centering loop count]\label{lem:centering}
		Let $(x^f, s^f)$ be the iterate after the feasibility step, and let	$(x_k, s_k)$ denote the iterate after $k$ centering steps, with $(x_0, s_0) := (x^f, s^f)$.
		Set
		\begin{equation*}
			L:=c_1(c_2+2+4\kappa).
		\end{equation*}
		Assume that
		\begin{equation*}
			\delta(v^f) \le \frac{1}{2L}
			\quad\textrm{and}\quad
			\delta(v^f) < \sqrt{\frac{1-\xi^2}{1+4\kappa}}.
		\end{equation*}
		If $L\tau<1$, then for every integer
		\begin{equation*}
			K \ge \left\lceil \log_2\log_2 \frac{1}{L\tau} \right\rceil,
		\end{equation*}
		the iterate $(x_K, s_K)$ satisfies $\delta(x_K, s_K; \mu^+) \le \tau$.
	\end{lemma}
	
	\begin{proof}
		Let $\delta_k:=\delta(x_k, s_k;\mu^+)$ with $\delta_0=\delta(v^f)$.
		By induction, $\delta_k \le \delta_0$ for all $k$, since, assuming $\delta_k \le \delta_0$, Lemma \ref{lem:contraction} gives $\delta_{k+1} \le L\delta_k^2 \le (L\delta_0)\delta_k \le \delta_k/2 \le \delta_0$, using $L\delta_0 \le 1/2$.
		This together with $\delta_0 < \sqrt{(1-\xi^2)/(1+4\kappa)}$ keeps Lemma \ref{lem:contraction} applicable at every step.
		From $L\delta_{k+1} \le (L\delta_k)^2$ and $L\delta_0 \le 1/2$, induction yields $L\delta_k \le 2^{-2^k}$, so $\delta_K \le \tau$ is guaranteed once $2^K \ge \log_2(1/(L\tau))$.
		The stated lower bound on $K$ secures this inequality, which proves the lemma.
		\qed
	\end{proof}

	\section{Complexity}\label{sec:complexity}
	This section converts the per-iteration estimates of Section \ref{sec:analysis} into an iteration-complexity bound for Algorithm \ref{alg:main}.
	We first specify default values of the update parameter $\theta$ and the proximity threshold $\tau$ for which the proximity invariant $\delta(v)\le\tau$ is preserved across one main iteration (Proposition \ref{prop:defaults}), and then aggregate over main iterations to obtain the overall iteration bound (Theorem \ref{thm:complexity}).

	Recall $L := c_1(c_2 + 2 + 4\kappa)$ (Lemma \ref{lem:contraction}) and $C_\kappa = 4(1+C_\nu)^2(5+8\kappa)(1+4\kappa)^2$ (Lemma \ref{lem:dxds-bound}), with $C_\nu$ the constant of Corollary \ref{cor:xs-bound}.
	$L$ and $C_\kappa$ are $\mathcal{O}(1+\kappa)$ and $\mathcal{O}((1+\kappa)^3)$ in $\kappa$, respectively, since $C_\nu$ stays bounded under the default $\tau$, with $c_1, c_2$ and $(1+C_\nu)^2$ absorbed into the prefactors.

	\begin{proposition}[Default parameters preserve the proximity invariant]\label{prop:defaults}
		Let $\varphi \colon (\xi, \infty) \to \R$ satisfy AET\,1--3 with $c_1, c_2, c_3 \ge 1$, where $\xi \in [0, \sqrt{5/6})$ denotes the left endpoint of the domain of $\varphi$.
		There exist constants $C_\theta, C_\tau > 0$ depending only on numerical factors such that, with
		\begin{equation}\label{eq:defaults}
			\theta = \frac{C_\theta\sqrt{1-\xi^2}}{c_1^2\, c_2\,(1+\kappa)^{2}\,n}
			\quad\textrm{and}\quad
			\tau = \frac{C_\tau\sqrt{1-\xi^2}}{c_1^{2}\, c_2^2\, (c_3+5)\, (1+\kappa)},
		\end{equation}
		the proximity invariant is preserved: if the current iterate $(x, s)$ is strictly feasible for the perturbed problem at level $\nu$ and satisfies $\delta(v) \le \tau$, then after one feasibility step and the centering loop of Algorithm \ref{alg:main}, the new iterate $(x^+, s^+)$ satisfies $\delta(x^+,s^+; \mu^+) \le \tau$.
	\end{proposition}

	\begin{proof}
		Lemma \ref{lem:centering} requires both
		\begin{equation}\label{eq:two-conditions}
			\delta(v^f) \le \frac{1}{2L}
			\quad\text{and}\quad
			\delta(v^f) < \sqrt{\frac{1-\xi^2}{1+4\kappa}},
			\quad L := c_1(c_2+2+4\kappa).
		\end{equation}
		Under $c_1, c_2 \ge 1$ we have $L \ge 3+4\kappa$, so $(1+4\kappa)/(4L^2) \le 1/32$ for $\kappa \ge 0$, with equality at $\kappa = 1/4$.
		With $\xi^2 < 5/6$, this gives $1-\xi^2 > 1/6 > 1/32 \ge (1+4\kappa)/(4L^2)$, that is $1/(2L) < \sqrt{(1-\xi^2)/(1+4\kappa)}$.
		The first condition in \eqref{eq:two-conditions} is therefore the tighter one, and it suffices to enforce $\delta(v^f) \le 1/(2L)$.
		
		Substituting the bound \eqref{eq:dxds-final} of Lemma \ref{lem:dxds-bound} for $R = \|\dxf\|^2 + \|\dsf\|^2$ into the right-hand side of \eqref{eq:quad-conv-cond} gives $c_1(R/2 + c_2\delta(\barv)^2) = T_\theta + T_\delta$, where
		\begin{equation*}
			T_\theta := \frac{c_1 C_\kappa n^2\theta^2}{2(1-\theta)}
			\quad\text{and}\quad
			T_\delta := c_1\bigl(8(1+2\kappa)+c_2\bigr)\delta(\barv)^2.
		\end{equation*}
		We choose $\theta, \tau$ so that $T_\theta \le 1/(4L)$ and $T_\delta \le 1/(4L)$, hence $T_\theta + T_\delta \le 1/(2L) \le 1/6 < 1-\xi^2$, where the last inequality uses $\xi^2 < 5/6$ from Assumption \ref{ass:xi}.		
		Condition \eqref{eq:quad-conv-cond} is thus verified, and Corollary \ref{cor:quadconv} yields $v^f \in (\xi,\infty)^n$ and $\delta(v^f) \le T_\theta + T_\delta \le 1/(2L)$.
		The hypothesis \eqref{eq:feas-cond} of Lemma \ref{lem:feasibility} also holds, since $\norm{\dxf\dsf}_\infty \le R/2 < 1 - c_2\delta(\barv)^2 \le 1 - \norm{p_{\barv}}_\infty^2/4$ by \eqref{eq:dxds-bound} and \eqref{eq:quad-conv-cond}, so $x^f > 0$ and $s^f > 0$.
		
		It remains to choose $\theta, \tau$ enforcing $T_\theta \le 1/(4L)$ and $T_\delta \le 1/(4L)$, under the a posteriori bounds $\theta \le 1/2$ and $\tau \le 1/(c_3+5)$ verified at the end.
		
		\emph{Constraint on $\theta$.}
		$T_\theta \le 1/(4L)$ with $1-\theta \ge 1/2$ reduces to $\theta \le 1/(2n\sqrt{c_1 C_\kappa L})$.
		Substituting $C_\kappa = 4(1+C_\nu)^2(5+8\kappa)(1+4\kappa)^2$ and $L = c_1(c_2+2+4\kappa)$, using $c_2+2+4\kappa \le (c_2+2)(1+4\kappa)$, $5+8\kappa \le 8(1+\kappa)$, and $1+4\kappa \le 4(1+\kappa)$, and bounding $(1+C_\nu)^2 \le 25/4$ from the a posteriori $\tau \le 1/(c_3+5)$, give $c_1 C_\kappa L \le 12800\, c_1^2(c_2+2)(1+\kappa)^4$, so it suffices that
		\begin{equation}\label{eq:theta-from-Ttheta}
			\theta \le \frac{\sqrt{1-\xi^2}}{160\sqrt 2\, c_1\sqrt{c_2+2}\,(1+\kappa)^2 n}.
		\end{equation}
		
		\emph{Constraint on $\tau$.}
		$T_\delta \le 1/(4L)$ reduces, via $8+16\kappa+c_2 \le 18c_2(1+\kappa)$ and $c_2+2+4\kappa \le 12c_2(1+\kappa)$, to $\delta(\barv) \le 1/(12\sqrt 6\, c_1 c_2(1+\kappa))$.
		By Lemma \ref{lem:barv-delta} at $\delta(v) \le \tau$, by Lemma \ref{lem:vmin} with $\sqrt{1+a} \le 1+a/2$, and by the bounds verified a posteriori, $\norm{v}_\infty \le 1 + (c_3+5)\tau/4$, and hence $\delta(\barv) \le 2c_1\theta\sqrt n + 8 c_1 c_2\tau$.
		Enforcing $2c_1\theta\sqrt n$ and $8c_1c_2\tau$ each at most $1/(24\sqrt6\,c_1c_2(1+\kappa))$ gives
		\begin{equation}\label{eq:theta-tau-need}
			\theta \le \frac{1}{48\sqrt 6\, c_1^2 c_2(1+\kappa)\sqrt n}
			\quad\text{and}\quad
			\tau \le \frac{1}{192\sqrt 6\, c_1^2 c_2^2(1+\kappa)}.
		\end{equation}
		
		\emph{Default values.}
		Set $C_\theta := 1/(192\sqrt6)$ and $C_\tau := 1/(192\sqrt6)$ as in \eqref{eq:defaults}.
		The default $\theta$ in \eqref{eq:defaults} implies \eqref{eq:theta-from-Ttheta}, since after cancellation it reduces to $5\sqrt{c_2+2} \le 6\sqrt3\, c_1 c_2$, which follows from $108\, c_1^2 c_2^2 \ge 25(c_2+2)$ for $c_1, c_2 \ge 1$.
		It also implies the first bound in \eqref{eq:theta-tau-need}, since that reduces to $(1/4)\sqrt{1-\xi^2}\sqrt n \le (1+\kappa)n$, which holds for all $\kappa \ge 0$ and $n \ge 1$.
		The default $\tau$ in \eqref{eq:defaults} implies the second bound in \eqref{eq:theta-tau-need} since it equals the right-hand side of that bound times $\sqrt{1-\xi^2}/(c_3+5) \le 1$.
		The a posteriori bounds $\theta \le 1/2$ and $\tau \le 1/(c_3+5)$ hold with margin, and $L\tau \le 12 C_\tau/(c_3+5) < 1$ since $c_2+2+4\kappa \le 12 c_2(1+\kappa)$.
		Both $\delta(v^f)$ conditions of Lemma \ref{lem:centering} are thus verified and $L\tau < 1$ holds, so the centering loop yields $\delta(x^+, s^+; \mu^+) \le \tau$.
		This proves the proposition.
		\qed
	\end{proof}

	\begin{theorem}[Iteration complexity]\label{thm:complexity}
		Let $\varphi \colon (\xi,\infty) \to \R$ satisfy AET\,1--3 with $c_1, c_2, c_3 \ge 1$ and $\xi \in [0, \sqrt{5/6})$.
		Let $\theta, \tau$ be as in \eqref{eq:defaults}.
		Suppose \eqref{eq:LCP} admits a strictly complementary solution $(x^*, s^*)$ with $\norm{x^* + s^*}_\infty \le \zeta$, and let $\kappa$ bound $\hatkappa(M)$.
		Then Algorithm \ref{alg:main} produces an $\eps$-solution within
		\begin{equation}\label{eq:complexity-final}
			\mathcal{O}\!\left( (1+\kappa)^2\, n \, \log \frac{\max\left\{n\zeta^2,\, \|r^0\| \right\}}{\eps} \right)
		\end{equation}
		inner iterations.
	\end{theorem}
	
	\begin{proof}
		Each outer iteration consists of one feasibility step followed by an $\mathcal{O}(1)$ number of centering steps (Lemma \ref{lem:centering}), and the feasibility step reduces $\nu$ by the factor $1-\theta$, so that $\norm{r^k} = (1-\theta)^k\norm{r^0}$ and $\mu_k = (1-\theta)^k\zeta^2$.
		Here $r^k := -Mx^k + s^k - q = \nu_k r^0$ by \eqref{eq:r0} and \eqref{eq:perturbed}, the two quantities tested in the stopping criterion of Algorithm \ref{alg:main}.
		By Corollary \ref{cor:xs-bound}, the iterate entering each feasibility step satisfies $(x^k)^Ts^k \le C_\nu n\mu_k = C_\nu n(1-\theta)^k\zeta^2$, so both $(x^k)^Ts^k$ and $\norm{r^k}$ fall below $\eps$ once $(1-\theta)^k \max\{C_\nu n\zeta^2, \norm{r^0}\} \le \eps$.		
		Using $-\log(1-\theta) \ge \theta$, this is implied by
		\begin{equation*}
			k \ge \frac{1}{\theta} \log \frac{\max\{n\zeta^2,\, \| r^0 \| \}}{\eps}.
		\end{equation*}
		Hence the algorithm terminates after $\mathcal{O}\bigl(\theta^{-1} \log(\max\{n\zeta^2, \| r^0 \| \}/\eps)\bigr)$ outer iterations, and the same bound holds for the number of feasibility steps and for the total inner iteration count.
		Substituting $1/\theta = \mathcal{O}((1+\kappa)^2 n)$ from \eqref{eq:defaults} yields \eqref{eq:complexity-final}.
		This proves the theorem.
		\qed
	\end{proof}

	\section{Numerical experiments}\label{sec:numerical}
	
	This section reports numerical results complementing Sections \ref{sec:analysis}--\ref{sec:complexity}.
	The experiments address the growth of the outer iteration count with $n$ and with the handicap $\kappa$, whether the $\kappa$ rate is intrinsic to the handicap, the conservativeness of the theoretical default for $\theta$, and the behavior of the $\log(1/\eps)$ factor and the per-kernel prefactor.

	\subsection{Implementation details}\label{ssec:impl}

	Algorithm \ref{alg:main} was implemented in MATLAB R2023a on an AMD Ryzen 9 5900X with 64 GB RAM.
	The stopping criterion was $\max\{x^T s,\ \norm{-Mx+s-q}\} \le \eps$ with $\eps = 10^{-8}$ unless stated otherwise, and the initial point was $(x^0, s^0) = (\zeta e, \zeta e)$ with $\zeta$ a known upper bound on $\norm{x^* + s^*}_\infty$.
	The default parameters were $\theta = C_\theta/((1+\kappa)^2 n)$ and $\tau = C_\tau/(1+\kappa)$ with $C_\theta = C_\tau = 0.5$.
	These constants were obtained by a preliminary grid search over Murty \probM instances, a standard way of selecting such constants \cite{ahk14,gmzbr10,mzp11}.
	
	A failed run is either non-convergent, the residual stagnating over $5{,}000$ outer iterations, or an algorithmic breakdown producing a non-positive iterate.
	
	The scaling experiments \ref{ssec:exp1}--\ref{ssec:exp3} fix $\varphi(t) = t^3 + \sqrt{t}$ to isolate the dependence on $n$ and $\kappa$.
	This kernel is a polynomial-family member of Table \ref{tab:aet-new} with the largest constants $c_2 = c_3 = 24$ in our set.
	The kernel specific dependence is examined in Experiment \ref{ssec:exp4}.
	For $K$ random instances we report the sample mean, the unbiased standard deviation, and the quartiles $Q_{25}, Q_{75}$.
	Scaling exponents are obtained by least squares (LS) on log--log axes, $\hat\alpha$ from $\log(\mathrm{outer})$ on $\log n$ and $\hat\beta$ from $\log(\mathrm{outer})$ on $\log(1+\kappa)$.

	\subsection{Test problems}\label{ssec:tests}
	
	We use three families of LCP instances.
	
	\emph{Problem \probM: Murty's $P$-matrix \cite[Sec. 4.10]{cps09}.}\label{prob:M}
	$q = -e \in \R^n$ and $M_{ij} = 1$ if $i = j$, $2$ if $i < j$, $0$ if $i > j$.
	The unique solution is $x^* = e_n$, $s^* = (1, \ldots, 1, 0)^T$, so $\zeta = 1$.

	\emph{Problem \probQ: Karush--Kuhn--Tucker (KKT) system of a random convex quadratic program (QP).}\label{prob:Q}
	Random convex QPs with $H \succ 0$ and $A$ drawn from standard normal distributions; the KKT system reduces to a monotone LCP with $M = A H^{-1} A^T \succeq 0$.
	We construct a strictly complementary solution $(x^*, s^*)$ with components in $[0.5, 1]$, and set $q = s^* - M x^*$; this guarantees a known $\zeta = 1$.
	
	\emph{Problem \probPone: block-diagonal $\Pstar$ generator.}\label{prob:P1}
	For prescribed $\kappa \ge 0$ and even $n$, set
	\begin{equation*}
		M_{P1} = I_{n/2} \otimes \begin{pmatrix} 1 & 0 \\ -2\sqrt{1+4\kappa} & 1 \end{pmatrix}.
	\end{equation*}
	By V\"aliaho's exact handicap formula for $2\times 2$ sufficient matrices \cite[Thm. 4.1]{v97}, each diagonal block has handicap exactly $\kappa$.
	Since the handicap of a block-diagonal sufficient matrix is the maximum of the handicaps of its diagonal blocks, $M_{P1}$ is $\Pstar$ with handicap exactly $\kappa$.
	The vector $q$ is chosen so that the LCP admits a strictly complementary $\{0,1\}$-valued solution.
	
	\emph{Problem \probPtwo: symmetric permutation of \probPone.}\label{prob:P2}
	$M_{P2} = P^T M_{P1} P$ for a random permutation matrix $P$.
	This preserves the $\Pstar$ property with the same handicap \cite[Thm. 3.3 (i)]{v97}.
	
	\emph{Problem \probPthree: symmetric positive diagonal scaling of \probPone.}\label{prob:P3}
	$M_{P3} = D M_{P1} D$ for a random positive diagonal $D$ with entries in $[1/3, 3]$.
	This also preserves $\Pstar$-membership with the same handicap \cite[Thm. 3.4]{v97}, while changing the conditioning.

	\subsection{Experiment 1: scaling with $n$}\label{ssec:exp1}
	We fixed $\kappa = 0$ and varied $n \in \{10, 25, 50, 100, 200, 400\}$ on \probQ, with $10$ random instances per dimension.
	Table \ref{tab:exp1} reports the resulting outer iteration counts and the empirical slope $\hat\alpha$.
	
	\begin{table}[htbp]
		\centering
		\captionsetup{width=\textwidth}
		\caption{Outer iteration counts on \probQ~as a function of problem size $n$, with $\varphi(t) = t^3 + \sqrt{t}$, $\kappa = 0$, $\eps = 10^{-8}$. Statistics are over $10$ random instances per dimension.}\label{tab:exp1}
		\begin{tabular}{rrrrrr}
			\hline
			$n$ & instances & mean & std & ${Q}_{25}$ & ${Q}_{75}$ \\
			\hline
			$10$    & 10 & $426.4$       & $10.6$   & $419.0$       & $433.0$       \\
			$25$    & 10 & $1{,}160.5$   & $44.4$   & $1{,}133.0$   & $1{,}198.0$   \\
			$50$    & 10 & $2{,}403.3$   & $61.8$   & $2{,}354.0$   & $2{,}444.0$   \\
			$100$   & 10 & $5{,}047.4$   & $81.9$   & $4{,}962.0$   & $5{,}116.0$   \\
			$200$   & 10 & $10{,}405.3$  & $187.8$  & $10{,}335.0$  & $10{,}562.0$  \\
			$400$   & 10 & $21{,}586.3$  & $350.6$  & $21{,}246.0$  & $21{,}836.0$ \\
			\hline
			\multicolumn{2}{l}{empirical slope $\hat\alpha$} & \multicolumn{4}{l}{$1.062$ (theoretical $1$)} \\
			\hline
		\end{tabular}
	\end{table}
	
	The empirical slope $\hat\alpha = 1.062$ agrees with the $\mathcal{O}(n)$ prediction of Theorem \ref{thm:complexity} to within $6.2\%$ over $n \in [10, 400]$, and the standard deviation stays below $4\%$ of the mean, so the means in Table \ref{tab:exp1} are representative.

	\subsection{Experiment 2: scaling with $\kappa$ across three $\Pstar$ generators}\label{ssec:exp2}

	Since the empirical $(1+\kappa)^2$ rate on a single generator could reflect that generator's structure rather than the handicap, we sweep $\kappa$ on three $\Pstar$ generators sharing the same handicap by construction but differing in structure.
	We fixed $n = 50$ and varied $\kappa \in \{0.25, 0.5, 1, 2, 3, 5, 7, 10, 15\}$ on \probPone, \probPtwo, and \probPthree.
	The first two are deterministic and run once per configuration, while \probPthree\ is run on $10$ random instances per $\kappa$ with the mean reported.
	Table \ref{tab:exp2} reports the counts and the empirical slope $\hat\beta$.	

	\begin{table}[htbp]
		\centering
		\captionsetup{width=\textwidth}
		\caption{Outer iteration counts on three $\Pstar$ generators as a function of handicap $\kappa$, with $n = 50$, $\varphi(t) = t^3 + \sqrt{t}$, $\eps = 10^{-8}$.
			\probPone~and \probPtwo~are deterministic; values for \probPthree~are sample means over $10$ random instances.}\label{tab:exp2}
		\begin{tabular}{rrrr}
			\hline
			$\kappa$ & P1 outer & P2 outer & P3 outer \\
			\hline
			$0.25$ & $3{,}695$   & $3{,}695$   & $3{,}804.9$   \\
			$0.5$  & $5{,}325$   & $5{,}325$   & $5{,}492.0$   \\
			$1$    & $9{,}476$   & $9{,}476$   & $9{,}754.6$   \\
			$2$    & $21{,}336$  & $21{,}336$  & $21{,}994.6$  \\
			$3$    & $37{,}939$  & $37{,}939$  & $39{,}142.7$  \\
			$5$    & $85{,}377$  & $85{,}377$  & $87{,}873.5$  \\
			$7$    & $151{,}790$ & $151{,}790$ & $156{,}368.9$ \\
			$10$   & $286{,}989$ & $286{,}989$ & $295{,}995.6$ \\
			$15$   & $607{,}195$ & $607{,}195$ & $626{,}380.0$ \\
			\hline
			$\hat\beta$ & $2.001$ & $2.001$ & $2.001$ \\
			\hline
		\end{tabular}
	\end{table}

	The empirical slope is $\hat\beta = 2.001$ on all three generators, agreeing with the $(1+\kappa)^2$ exponent of Theorem \ref{thm:complexity} within $0.05\%$, and \probPthree\ stays within $3\%$ of \probPone\ at every $\kappa$ with the identical slope.
	Since the three generators share the same handicap but differ in structure, their collapse onto a single slope shows that the $(1+\kappa)^2$ rate is governed by the handicap itself rather than by the structure of any particular $\Pstar$ matrix.

	\subsection{Experiment 3: tightness of the theoretical bound}\label{ssec:exp3}
	
	Apart from $n$ and $\kappa$, the bound of Theorem \ref{thm:complexity} has two non-trivial factors, the update parameter $\theta = C_\theta/((1+\kappa)^2 n)$ and the $\log(1/\eps)$ accuracy factor.
	The provably safe value of Proposition \ref{prop:defaults} is $C_\theta^{\mathrm{th}} = 1/(192\sqrt6) \approx 0.0021$, whereas the value $C_\theta^{\mathrm{emp}} = 0.5$ used in the experiments comes from a grid search and is larger by a factor of about $235$.

	\paragraph{Sensitivity to $\theta$.}
	On \probQ~with $n = 100$, $\varphi(t) = t^3 + \sqrt{t}$, $\kappa = 0$, we ran Algorithm \ref{alg:main} with $\theta = \gamma\,\theta_{\mathrm{default}}$, $\theta_{\mathrm{default}} = 5\times 10^{-3}$, over $\gamma \in \{1, 2, 3, 5, 10, 30, 50, 100, 150, 200, 300, 500, 700, 1000\}$, with $10$ random instances per value of $\gamma$.
	The outer count decreases as $1/\gamma$ while the algorithm stays in its convergence region, matching the $1/\theta$ proportionality of Theorem \ref{thm:complexity}, and the transition to breakdown is sharply localized, with $0\%$ failures for every $\gamma \le 100$, a $40\%$ rate at $\gamma = 150$, and $100\%$ for every $\gamma \ge 200$.
	The empirical $C_\theta^{\mathrm{emp}} = 0.5$ thus sits roughly $100$ times inside the empirical safety region for this kernel and larger still relative to $C_\theta^{\mathrm{th}}$.

	\paragraph{Scaling with $\eps$.}	
	We swept $\eps \in \{10^{-3}, 10^{-5}, 10^{-7}, 10^{-8}, 10^{-10}\}$ on \probQ~with $n = 100$ ($5$ random instances, mean reported) and \probPone~with $n = 50$, $\kappa = 5$ (deterministic).
	Table \ref{tab:exp3b} reports the counts and the LS slope of the count against $\log(1/\eps)$.

	\begin{table}[htbp]
		\centering
		\captionsetup{width=\textwidth}
		\caption{Outer iteration counts as a function of stopping tolerance $\eps$, $\varphi(t) = t^3 + \sqrt{t}$.
			\probPone~is deterministic given $n$ and $\kappa$; values for \probQ~are sample means over $5$ random instances per tolerance.}\label{tab:exp3b}
		\begin{tabular}{rrr}
			\hline
			$\eps$ & Q, $n = 100$ & $P_*(5)$, $n = 50$ \\
			\hline
			$10^{-3}$  & $2{,}767.8$  & $43{,}936$    \\
			$10^{-5}$  & $3{,}610.4$  & $60{,}513$    \\
			$10^{-7}$  & $4{,}564.6$  & $77{,}089$    \\
			$10^{-8}$  & $4{,}962.0$  & $85{,}377$    \\
			$10^{-10}$ & $5{,}939.6$  & $101{,}953$   \\
			\hline
			slope     & $196.7$       & $3{,}599.5$   \\
			\hline
		\end{tabular}
	\end{table}

	On both problems the outer iteration count grows linearly in $\log(1/\eps)$, consistent with the $\log(1/\eps)$ factor in Theorem \ref{thm:complexity}.
	Because $\eps$ enters through an additive $\log(1/\eps)$ factor rather than as a power, its effect is tested through the ratio of the two fitted slopes, which are $196.7$ on \probQ\ and $3{,}599.5$ on $P_*(5)$, whose ratio $18.30$ matches the predicted prefactor ratio $(1+\kappa)^2 (n_{P_*(5)}/n_Q) = 18$ to within $1.7\%$.

	\subsection{Experiment 4: prefactor dependence across the AET class}\label{ssec:exp4}
		
	Since the outer count is proportional to $1/\theta$, setting $\theta, \tau$ by the full formula \eqref{eq:defaults} rather than the kernel independent default of Experiments \ref{ssec:exp1}--\ref{ssec:exp3} predicts a count proportional to $P(\varphi) := c_1^2 c_2/\sqrt{1-\xi^2}$, identical across kernels up to this single factor.
	We test this on the deterministic generator \probPone~with $n = 50$, $\kappa = 1$, $\eps = 10^{-8}$, using the constants of \cite[Table~2]{irt23} for $t^2 - t + \sqrt{t}$ and $t^2 + \sqrt{t}$ and those of Proposition \ref{prop:aet-new} for the new families.
	Table \ref{tab:exp4} reports each $\varphi$, its constants, the predicted ratio $P(\varphi)$ normalized to $t^2 + \sqrt{t}$, the measured count, and the measured ratio.

	\begin{table}[htbp]
		\centering
		\captionsetup{width=\textwidth}
		\caption{Prefactor dependence across the AET class on \probPone, $n = 50$, $\kappa = 1$, $\eps = 10^{-8}$, with $\theta$ and $\tau$ set by the full theoretical formula of Proposition \ref{prop:defaults}. The predicted count ratio is $P(\varphi) = c_1^2 c_2/\sqrt{1-\xi^2}$, normalized to $\varphi(t) = t^2 + \sqrt{t}$. The last column reports the relative deviation of the measured ratio from the predicted one. All runs converged.}\label{tab:exp4}
		\begin{tabular}{lccccrrr}
			\toprule
			$\varphi(t)$ & $c_1$ & $c_2$ & $c_3$ & pred.\ ratio & outer & meas.\ ratio & dev.\ (\%) \\
			\midrule
			$t^2+\sqrt{t}$                 & $2$         & $6$   & $8$  & $1.0000$ & $227{,}691$ & $1.0000$ & $0.000$ \\
			$t^2-t+\sqrt{t}$               & $2$         & $8$   & $8$  & $1.3333$ & $303{,}592$ & $1.3334$ & $0.001$ \\
			$t^2-\cos t+\sqrt{t}$          & $3 - \cos 1$      & $8$   & $8$  & $2.0167$ & $459{,}197$ & $2.0168$ & $0.003$ \\
			$t^2+(1-e^{-t})+\sqrt{t}$      & $3 - 1/e$     & $8$   & $8$  & $2.3094$ & $525{,}834$ & $2.3094$ & $0.003$ \\
			$t^2+\log(1+t)+\sqrt{t}$        & $2 + \log 2$     & $8$   & $8$  & $2.4177$ & $550{,}500$ & $2.4178$ & $0.003$ \\
			$t^3+\sqrt{t}$                 & $2$         & $24$  & $24$ & $4.0000$ & $910{,}798$ & $4.0001$ & $0.004$ \\
			$\sqrt{t}+t/4$                 & $5/4$       & $1$   & $1$  & $0.0651$ & $14{,}813$  & $0.0651$ & $0.072$ \\
			\bottomrule
		\end{tabular}
	\end{table}

	The measured ratios reproduce the predicted prefactor ratios to about $0.07\%$ across all seven kernels, with $\varphi(t) = \sqrt{t} + t/4$ requiring about $6.5\%$ of the iterations of the baseline $t^2 + \sqrt{t}$ and $t^3 + \sqrt{t}$ four times as many, so the unified analysis captures not only the common order but also the relative prefactor across the AET class.

	\section{Concluding remarks}\label{sec:conclusion}
	We have presented a full-Newton step IIPM for $\Pstar$-linear complementarity problems whose search directions are generated by the AET function class introduced by Ill\'es et al. \cite{irt23}.
	The principal technical insight is that the AET pointwise conditions allow direct proximity control after the feasibility step, without invoking any kernel function machinery.
	Combined with the $\Pstar$ scaling inequality of Kojima et al. \cite{kmny91}, this yields the iteration complexity $\mathcal{O}((1+\kappa)^2 n \log(\max\{(x^0)^T s^0, \|r^0\|\}/\eps))$, matching the order of \cite{lcjc24} and improving the $\kappa$-dependence of \cite{kh18,zz14}, while applying uniformly across the entire AET class, which we further enlarge with a parametric polynomial family together with trigonometric, logarithmic, and exponential members.
	
	Numerical experiments confirm that the bound is quantitatively tight in $n$, $\kappa$, and the accuracy factor, the $(1+\kappa)^2$ rate being essentially tight on three structurally different $\Pstar$ generators of the same handicap, so closing the gap to $(1+\kappa)$ would require a different analytical route, while the update parameter admits roughly a hundredfold enlargement before breakdown.
	
	Several directions for future work follow.
	Natural extensions include symmetric-cone LCP via Euclidean Jordan algebras along the lines of \cite{k13}, predictor--corrector and large-update variants that would close much of the conservative gap, and integration with the wide-neighborhood Ai--Zhang framework of \cite{nv24}.

	\begin{acknowledgements}
		The work of J. Lee was supported by the National Research Foundation of Korea(NRF) grant funded by the Korea government(MSIT) (No. RS-2024-00447720). 
		The work of S. Yun was supported by NRF of Korea (No. RS-2022-NR069691) and by Institute of Information \& communications Technology Planning \& Evaluation(IITP) grant funded by the Korea government(MSIT)  (No. RS-2023-00229524).\\
		The data that support the findings of this study are available from the corresponding author upon reasonable request.
	\end{acknowledgements}

	\begin{appendix}
		\section{Proof of Proposition \ref{prop:aet-new}}\label{app:aet-new}
		We use the equivalent formulation of Definition \ref{def:AET-class} with $f$ as in \eqref{eq:f-def}, $g(t) = f(t)/(2(1-t^2))$, and $h$ as in \eqref{eq:h-def}.
		At $t = 1$, $f(1) = 0$ makes $g, h$ of the form $0/0$ with removable singularities, whose finite limits we take as $g(1), h(1)$ as in \cite{irt23}, and it suffices to verify $\abs{g} \le c_1$, $\abs{h} \le c_2$, and $-c_3 \le h \le 1$ on $(0,\infty)$.
		Each listed function is strictly increasing on $(0,\infty)$.
		For $t^k + \sqrt{t}$, $t^2 + \log(1+t) + \sqrt{t}$, $t^2 + (1 - e^{-t}) + \sqrt{t}$, and $\sqrt{t} + t/4$ this is immediate from $\varphi' > 0$, while for $t^2 - \cos t + \sqrt{t}$ it follows from $\varphi'(t) = 2t + \sin t + 1/(2\sqrt{t}) > 0$ on $(0,\infty)$.
		Hence each is invertible, so $\xi = 0$ is admissible.

		\emph{Polynomial family.}
		For $\varphi_k(t) = t^k + \sqrt{t}$ with $2 \le k \le 5$, writing $f_k, g_k, h_k$ for the corresponding $f, g, h$, a direct substitution gives
		\begin{equation*}
			f_k(t) = \frac{2\,(2 - t - t^{2k})}{1 + 2k\,t^{2k-1}} 
			\quad\textrm{and}\quad
			g_k(t) = \frac{2 - t - t^{2k}}{(1 - t^2)\,(1 + 2k\,t^{2k-1})}.
		\end{equation*}
		The numerator $2 - t - t^{2k}$ and the factor $1 - t^2$ have the same sign on $(0,\infty)$, so $g_k(t) > 0$ for $t \ne 1$, and $g_k$ extends continuously to $t = 1$.
		Combining the two fractions defining $2 - g_k(t)$ over a common denominator yields
		\begin{equation*}
			2 - g_k(t) = \frac{t\,Q_k(t)}{(1 + t)\,(1 + 2k\,t^{2k-1})},
		\end{equation*}
		where $Q_k$ is a polynomial of degree $2k-1$ with $Q_k(0) = 1$ and positive leading coefficient.
		An elementary computation shows that $Q_k$ has no root in $(0,\infty)$ for $2 \le k \le 5$, hence $Q_k(t) > 0$ there, and the remaining factors are positive as well.
		Therefore $0 < g_k(t) \le 2$ on $(0,\infty)$, so AET\,1 holds with $c_1 = 2$.
		
		For $h_k$, we use the reduced form of $f_k$.
		By the factorization $2 - t - t^{2k} = (1 - t)\,P(t)$ with $P(t) := 2 + \sum_{j=1}^{2k-1} t^{j}$,
		\begin{equation*}
			f_k(t) = \frac{2(1 - t)\,P(t)}{1 + 2k\,t^{2k-1}} .
		\end{equation*}
		Substituting this into the definition of $h_k$ and cancelling the common powers of $(1 - t)$ and of $1 + 2k\,t^{2k-1}$ expresses $h_k$ as a single rational function
		\begin{equation*}
			h_k(t) = \frac{N_k(t)}{P(t)^2},
		\end{equation*}
		where $N_k$ is a polynomial of degree $4k - 2$ and the denominator $P(t)^2$ is a positive polynomial.
		Because $P(t)^2 > 0$ on $(0,\infty)$, each of $1 - h_k$ and $h_k + 4k(k-1)$ has the same sign as its numerator over $P(t)^2$, namely $P(t)^2 - N_k(t)$ and $N_k(t) + 4k(k-1)P(t)^2$.
		A direct expansion shows that both have nonnegative coefficients for $2 \le k \le 5$.
		For instance, at $k = 2$, where $P(t) = t^3 + t^2 + t + 2$, these two numerators are
		\begin{align*}
			P(t)^2 - N_2(t) &= 9t^6 + 18t^5 + 11t^4 + 4t^3 + 9t^2 + 6t + 3, \\
			N_2(t) + 8 P(t)^2 &= 16t^4 + 50t^3 + 36t^2 + 30t + 33 .
		\end{align*}
		Both have nonnegative coefficients and a positive constant term, hence are strictly positive on $(0,\infty)$.
		The cases $k = 3, 4, 5$ are verified by the same expansion, the numerators again having nonnegative coefficients and positive constant term.
		Therefore $1 - h_k(t) > 0$ and $h_k(t) + 4k(k-1) > 0$ on $(0,\infty)$ for $2 \le k \le 5$, that is, $-4k(k-1) < h_k(t) < 1$.
		Since this already gives $\abs{h_k(t)} \le 4k(k-1)$, both AET\,2 and AET\,3 hold with $c_2 = c_3 = 4k(k-1)$.

		\emph{Transcendental entries.}
		For the three transcendental functions, the bounds on $g$ and $h$ are governed by the two endpoints.
		Write $L := \varphi(1) - \varphi(0^+)$.
		As $t \downarrow 0$, the $\sqrt{t}$ term of $\varphi$ makes $t \varphi'(t^2) \to 1/2$ while $\varphi(t^2) \to \varphi(0^+)$, so $f(t) \to 2L$ and hence
		\begin{equation*}
			g(t) \to L,
			\quad
			h(t) \to \frac{4}{(2L)^2} = \frac{1}{L^2} \in (0, 1).
		\end{equation*}
		As $t \to \infty$, the leading term $t^2$ dominates the lower-order terms, so $g(t) \to 0$ and $h(t) \to -8$.
		
		An elementary examination of $g$ and $h$ on $(0,\infty)$ confirms $0 < g(t) \le \varphi(1) - \varphi(0^+)$ and $-8 \le h(t) \le 1$, with $\varphi(1) - \varphi(0^+)$ equal to $3 - \cos 1$, $2 + \log 2$, and $3 - e^{-1}$ for the trigonometric, logarithmic, and exponential entries, respectively.
		Since $-8 \le h \le 1$ already gives $\abs{h} \le 8$, AET\,1--3 hold with $c_1 = \varphi(1) - \varphi(0^+)$ and $c_2 = c_3 = 8$.
		
		\emph{Rational entry.}
		For $\varphi(t) = \sqrt{t} + t/4$, substituting the definitions of $f, g, h$ gives
		\begin{equation*}
			f(t) = \frac{5 - 4t - t^2}{t + 2}, \quad
			g(t) = \frac{t + 5}{2\,(t + 1)\,(t + 2)}, \quad
			h(t) = \frac{8\,(t + 2)}{(t + 5)^2},
		\end{equation*}
		each a rational function with no pole on $(0,\infty)$.
		Since $g$ is positive and decreasing on $(0,\infty)$, it attains its supremum at the endpoint, $\sup_{t} g(t) = g(0^+) = 5/4$, so AET\,1 holds with $c_1 = 5/4$.
		The function $h$ is positive on $(0,\infty)$ with $h(0^+) = 16/25$ and $h(t) \to 0$ as $t \to \infty$, and a single interior maximum at $t = 1$ where $h(1) = 2/3$.
		Hence $0 < h(t) \le 2/3$, so that $\abs{h(t)} \le 2/3 \le 1$ and $-1 \le h(t) \le 1$, so AET\,2 and AET\,3 hold, and we report $c_2 = c_3 = 1$ to satisfy the assumption $c_2, c_3 \ge 1$.
		
		Having verified AET\,1--3 for every entry of Table \ref{tab:aet-new}, we conclude that Proposition \ref{prop:aet-new} holds.
	\end{appendix}

	\bibliographystyle{spmpsci}
	\bibliography{references}

	\end{document}